\documentclass[psamsfont,a4paper,12pt]{amsart}

\usepackage[utf8]{inputenc}
\usepackage{amsthm}
\usepackage{amssymb}
\usepackage{amsmath}
\usepackage{graphicx}
\usepackage{tikz}
\usepackage{cancel}
\usepackage{hyperref}
\usepackage{mathtools}
\usepackage[normalem]{ulem}
\usepackage{enumitem}
\usepackage{dsfont}
\usepackage[letterpaper, portrait, margin=1in]{geometry}

\newtheorem{theorem}{Theorem}[section]
\newtheorem{corollary}[theorem]{Corollary}
\newtheorem{prop}[theorem]{Proposition}
\newtheorem{lemma}[theorem]{Lemma}
\theoremstyle{definition}
\newtheorem*{definition}{Definition}
\newtheorem*{remark}{Remark}

\numberwithin{equation}{section}

\newcommand{\Z}{\mathbb{Z}}

\newcommand{\C}{\mathbb{C}}

\newcommand{\X}{\mathbb{X}}
\newcommand{\Sq}{\mathbb{S}}
\newcommand{\Prime}{\mathbb{P}}

\newcommand{\gam}{\gamma}
\newcommand{\lam}{\lambda}
\newcommand{\e}{\varepsilon}
\newcommand{\s}{\sigma}

\newcommand{\sminus}{\backslash}

\newcommand{\modd}{\operatorname{mod}\,}

\newcommand{\Ind}{\mathds{1}}

\newcommand{\Real}{\operatorname{Re}}

\newcommand{\Part}{\mathcal{P}}
\newcommand{\PX}{\mathcal{P}_\mathbb{X}}

\newcommand{\PRHP}{H}

\title{Analytic Continuation and Roots of Subset Partition Zeta Functions}
\author{Joshua Hunt}
\address{Department of Mathematics, Clemson University, Clemson, SC 29634}
\email{jhunt7@clemson.edu}

\begin{document}

\begin{abstract}
    We study a generalization of the Riemann zeta function obtained by summing over subsets of integer partitions. We provide sufficient conditions for the existence of an analytic continuation for zeta functions over partitions with parts from subsets of positive integers by expressing them in terms of classical Dirichlet series. We also investigate the existence and locations of singularities and roots for these partition zeta functions. In particular, we show that partition zeta functions with analytic continuation to the right half-plane need not have roots, and we provide specific examples without roots in this domain, answering a question of Schneider. Finally, we argue that if the Riemann Hypothesis is true, then every point on the imaginary axis is a limit of singularities of these partition zeta functions, preventing further analytic continuation.  
\end{abstract}

\maketitle

\section{Introduction}
Let $\Z^+$ denote the positive integers. Let $\Part$ denote the set of all \textit{integer partitions}. The set $\Part$ contains partitions of every number, partitions of arbitrary length, and partitions with parts from all of $\Z^+$. For a subset $\X\subseteq \Z^+$, we denote by $\Part_\X$ the set of partitions with parts from the set $\X$, which we call \textit{subset partitions} (with the convention that $\emptyset\in \Part_\X$ for any set $\X\subseteq\Z^+$). For example, we can consider the partition $(7,5,5,2)\in \Part_\mathbb{P}$, where $\mathbb{P}$ is the set of prime numbers. 

In \cite{SBasic}, Schneider introduces the following multiplicative statistic on partitions.  

\begin{definition}
    We define the \textit{norm} of a partition $\lam\in \Part$, denoted $n_\lam$, to be the product of its parts if $\lam\neq \emptyset$ or $n_\emptyset := 1$ if $\lam=\emptyset$.
\end{definition}
\noindent
By the fundamental theorem of arithmetic, the map between $\Part_\Prime$ and $\Z^+$ given by $\lam\mapsto n_\lam$ is a bijection. For example, we associate
\begin{align*}
    7 &\longleftrightarrow (7) \\
    12 &\longleftrightarrow (3,2,2) \\
    36 &\longleftrightarrow (3,3,2,2)
\end{align*}
In the example above, notice that both $(7)$ and $(3,2,2)$ are partitions of $7$ but under this map they are associated to different integers. 

This correspondence immediately raises the question of whether number theoretic objects may be expressed in terms of partitions into prime parts. One may further ask if these expressions can be generalized to arbitrary subsets of partitions, and if these generalizations satisfy similar properties to their classical counterparts. In \cite{SZeta}, Schneider uses this intuition to define a partition-theoretic analog of the Riemann zeta function. 
\begin{definition}
    Let $\Part'\subseteq \Part$. Then for $\Real(s) > 1$, when the following expression converges absolutely we define the \textit{partition-theoretic zeta function} over $\Part'$ by
    $$\zeta_{\Part'}(s) := \sum_{\lam\in\Part'}\frac{1}{n_\lam^s}.$$
\end{definition}

\begin{remark}
    We can immediately note that $\Part'$ must be a proper subset of $\Part$ for the definition to make sense, since the inclusion of the partitions $\{(1),(1,1), (1,1,1),...\}$ would add a sum of infinite ones for any value of $s\in \C$. In the case of subset partitions, we note that $\zeta_{\PX}(s)$ diverges for all $s\in\C$ if $1\in\X$ by the same argument.
\end{remark}

The notation $\zeta_{\PX}(s)$ denotes the partition-theoretic zeta function taken over partitions with parts from $\X$, which we call a \textit{subset partition zeta function}. The Riemann zeta function is a special case of a subset partition zeta function, obtained by considering the partitions with prime parts. In particular, we have
$$\zeta(s) = \zeta_{\Part_\Prime}(s) = \sum_{\lam\in \Part_\Prime} \frac{1}{n_\lam^s} = \sum_{n\in \Z^+} \frac{1}{n^s},$$
for $\Real(s)>1$, since the partition norm is a bijection from $\Part_\Prime$ to $\Z^+$.  

Little is currently known about the analytic continuation, singularities, and roots of subset partition zeta functions. Ono, Rolen, and Schneider \cite{ORS} proved analytic continuation in the case of $\zeta_{\Part_{m\Z^+}}(s)$, where $m\Z^+:=\{mn:n\in\Z^+\}$. Specifically, they proved that for every $m> 1$, the function $\zeta_{\Part_{m\Z^+}}(s)$ has analytic continuation to the right half-plane apart from singularities at $s=\frac{1}{n}$ for each $n\in\Z^+$, and that there is no analytic continuation beyond the right half-plane. They also described some exact formulas for subset partition zeta functions where the parts lie in arithmetic progressions, of which $m\Z^+$ is a special case. They show the following equation for the logarithm of $\zeta_{\Part_{m\Z^+}}$ at integer inputs,
$$\log\zeta_{\Part_{m\Z^+}}(n) = n \sum_{\substack{k\geq 2 \\n|k}}\frac{\zeta(k)}{km^k},$$
valid for $m,n\geq 2$, along with some more complicated formulas for general arithmetic progressions. Notably, they do not define analytic continuation for $\zeta_{\Part_{a+m\Z^+}}(s)$ except in the case of $a=0$. 

Outside of the realm of subset partition zeta functions, Schneider and Sills \cite{SSills} have done a great deal of analysis on the class of fixed-length partition zeta functions. Letting $\ell(\lam)$ denote the number of parts or \textit{length} of the partition $\lam\in \Part$, Schneider and Sills define the family of fixed-length partition zeta functions
$\zeta_{\Part}(\{s\}^k) := \sum_{\ell(\lam)=k}n_\lam^{-s},$
and show that these expressions inherit meromorphic continuation to the entire complex plane for each $k\geq 1$.

In this paper, we provide sufficient conditions for the existence of analytic continuation for subset partition zeta functions. We prove Proposition \ref{NewLogZeta}, which provides an expression for the function $\log\zeta_{\PX}(s)$ in terms of its corresponding \textit{subset zeta function},
$$\zeta_{\X}(s) := \sum_{n\in \X}\frac{1}{n^s} = \sum_{n\geq 1} \frac{\Ind_{\X}(n)}{n^s},$$
which is valid for $\Real(s)>1$. Here $\Ind_\X$ denotes the indicator function for the set $\X\subseteq \Z^{+}\sminus \{1\}$. 

Certain subset zeta functions can be expressed in terms of the Riemann zeta function or other analogs thereof. Based on \cite{SqrfreeSqrfull} and \cite{Hurwitz}, we recall a few of these in Table \ref{examplesTable} below, the first three of which involve the Riemann zeta function and the final two of which involve the Hurwitz zeta function, defined as $\zeta(s,a) := \sum_{n\geq 0} \frac{1}{(n+a)^s},$ for $\Real(s)>1$ and $a>0$. 

\begin{table}[!ht]
    \centering
    {\renewcommand{\arraystretch}{2.0}%
    \begin{tabular}{|c|c|}
    \hline
    Set & Subset Zeta Function \\
    \hline
    $\Z_{\geq 2}$ & $\zeta_{\Z_{\geq 2}}(s) = \zeta(s)-1$ \\
    \hline 
    $F_k =\{k\text{-free numbers}\}\sminus\{1\}$ & $ \zeta_{F_k}(s) = \frac{\zeta(s)}{\zeta(ks)}-1$ \\
    \hline
    $\Sq = \{ \text{square-full numbers} \}\sminus\{1\}$ & $ \zeta_{\Sq}(s) = \frac{\zeta(2s)\zeta(3s)}{\zeta(6s)}-1$ \\ 
    \hline 
    $\begin{aligned}
    &\X_{a,q} = \{n> 1:n\equiv a(\modd q)\}, \\ &\text{for }q\in\Z^+,\, 1< a\leq q
    \end{aligned}$
    & $ \zeta_{\X_{a,q}}(s) = q^{-s}\zeta\left(s,\frac{a}{q}\right)$ \\
    \hline
    $\begin{aligned}
    &\X_{1,q} = \{n> 1:n\equiv 1(\modd q)\}, \\ &\text{for }q\in\Z^+
    \end{aligned}$ 
    & $ \zeta_{\X_{1,q}}(s) = q^{-s}\zeta\left(s,\frac{1}{q}\right)-1$ \\
    \hline
    \end{tabular}}
    \caption{}
    \label{examplesTable}
\end{table}

Note that the sets $\X_{a,q}$ are arithmetic progressions, and that the associated subset partition zeta functions were first studied by Ono, Rolen, and Schneider in \cite{ORS}. In particular, their $m\Z^+$ is equivalent to our set $\X_{m,m}$, so our results concerning $\zeta_{\Part_{\X_{a,q}}}(s)$ generalize their work. 

We prove (see Theorem \ref{zetaContin} below) that if the subset zeta function $\zeta_\X(s)$ has analytic continuation to the right half-plane apart from some singularities, then $\log\zeta_{\PX}(s)$ inherits analytic continuation to the right half-plane, apart from integer fractions of the same singularities. Further, we argue that $\zeta_{\PX}(s) = \exp\{\log\zeta_{\PX}(s)\}$ is a valid analytic continuation to the right half-plane, apart from potential singularities at the singularities of $\log\zeta_{\PX}(s)$. In the case where this continuation is meromorphic, we have the following theorem. 

\begin{theorem}\label{zetaMeroContin}
    Let $\X\subseteq \Z^+\sminus\{1\}$ be such that the subset zeta function $\zeta_\X(s)$ has meromorphic continuation to the right half-plane with poles at $s=\rho_1,\rho_2,\cdots$. Then, the function $\log\zeta_{\PX}(s)$ has meromorphic continuation to the right half-plane, with poles contained in $\{\rho_i/m: i,m\geq 1\}$. Moreover, the function $\zeta_{\PX}(s)$ has analytic continuation to the right half-plane via $\exp\{\log\zeta_{\PX}(s)\}$, except for essential singularities at the poles of $\log\zeta_{\PX}(s)$. 
\end{theorem}

Theorem \ref{zetaMeroContin} describes the analytic continuation and singularities of $\zeta_{\PX}(s)$. We prove the following theorem to characterize the roots of $\zeta_{\PX}(s)$ in the right half-plane when $\log\zeta_{\PX}(s)$ has meromorphic continuation.

\begin{theorem}\label{noZeros}
    Let $\X\subseteq \Z^+\sminus\{1\}$ be such that $\log\zeta_{\PX}(s)$ has meromorphic continuation to an open connected set $D\subseteq \C$. Then $\zeta_{\PX}(s)$ has analytic continuation to $D$ apart from essential singularities at the poles of $\log\zeta_{\PX}(s)$ and is nonzero everywhere on $D$. 
\end{theorem}

In particular, Theorem \ref{noZeros} implies that an analytically continued $\zeta_{\PX}(s)$ can only have roots at points where $\log\zeta_{\PX}(s)$ does not have analytic continuation. Each of the subset zeta functions in Table \ref{examplesTable} has meromorphic continuation to all of $\C$, so we may apply Theorems \ref{zetaMeroContin} and \ref{noZeros} to obtain the following corollary. 

\pagebreak

\begin{corollary}\label{BigCor}
    The following statements are true:
    \begin{enumerate}[wide, labelwidth=!, labelindent=5pt]
        \item[i.] For each $k\geq 2$, the partition zeta function $\zeta_{\Part_{F_k}}(s)$ has analytic continuation to the right half-plane apart from essential singularities contained in the set
        $$\{1/m:m\in\Z^+\}\cup \{\rho/km:m\in\Z^+,\;\zeta(\rho)=0, \rho \text{ nontrivial}\};$$
        \item[ii.] The partition zeta function $\zeta_{\Part_\Sq}(s)$ has analytic continuation to the right half-plane apart from essential singularities contained in the set
        $$\{1/2m:m\in\Z^+\}\cup\{1/3m: m\in\Z^+\}\cup \{\rho/6m:m\in\Z^+,\;\zeta(\rho)=0, \rho \text{ nontrivial} \};$$
        \item[iii.] For $q\in\Z^+$ and each $1\leq a\leq q$, the partition zeta function $\zeta_{\Part_{\X_{a,q}}}(s)$ has analytic continuation to the right half-plane apart from essential singularities at $s=1/m$ for $m\in\Z^+$.
    \end{enumerate}
    Further, none of these partition zeta functions have roots when $\Real(s)>0$.  
\end{corollary}

This corollary follows from the Riemann zeta and Hurwitz zeta functions with $a>0$ having analytic continuation to all of $\C$ apart from poles at $s=1$ \cite{A}.

In doing so, we also answer a question posed in a recent paper of Schneider. In \cite{SNew}, Schneider uses a new method of finding minima of subset partition zeta functions to search for roots, but conjectures that some partition zeta functions may not have roots, even in a wider domain after analytic continuation. Corollary \ref{BigCor} shows that this is true, providing entire families of subset partition zeta functions which have analytic continuation to the right half-plane and no roots in that domain.  

Finally, we show that assuming the truth of the Riemann Hypothesis, the right half-plane is the farthest we can continue the functions $\log\zeta_{\Part_{F_k}}(s)$, $\zeta_{\Part_{F_k}}(s)$, $\log\zeta_{\Part_{\Sq}}(s)$, and $\zeta_{\Part_{\Sq}}(s)$.

\begin{theorem}\label{naturalBound}
    Assume that the Riemann Hypothesis is true\footnote{At the time of writing, a Lean-verified proof of the Riemann Hypothesis generated by artificial intelligence has been announced by Levent Alp\"oge. It has since been independently compiled and condensed to a point near human readability \cite{RH1},\cite{RH2}.}. Then, every potential essential singularity of $\zeta_{\Part_{F_k}}(s)$ and $\zeta_{\Part_\Sq}(s)$ described in Corollary \ref{BigCor} is an essential singularity. Further, the imaginary axis is a natural boundary, in the sense that any neighborhood of every point on the imaginary axis contains a singularity of $\log\zeta_{\Part_{F_k}}(s)$ and $\zeta_{\Part_{F_k}}(s)$ for each $k\geq 2$. The same holds for $\log\zeta_{\Part_{\Sq}}(s)$ and $\zeta_{\Part_{\Sq}}(s)$. 
\end{theorem}

Thus, conditional on the Riemann Hypothesis, we fully characterize the continuation of the subset partition zeta function $\zeta_{\Part_{\Sq}}(s)$ and the family $\zeta_{\Part_{F_k}}(s)$ with $k\geq 2$. 

We emphasize the strange behavior of these subset partition zeta functions compared to the Riemann zeta function and its more well-studied analogs. Not only do these results imply that there exist partition zeta functions which have no roots with $\Real(s)>0$, but also that many of them have infinitely many essential singularities in this domain.

While we provide sufficient conditions for the existence of analytic continuation for subset partition zeta functions, and some infinite families of examples, a full characterization of the analytic continuation for these functions is still unknown for general sets $\X\subseteq \Z^+$. Finding subset partition zeta functions with analytic continuation and nontrivial roots would be of great interest, given that the question of the location of these roots is a direct analog of the Riemann Hypothesis. 

This paper is organized as follows. In Section 2, we discuss relevant results from partition theory and complex analysis. In particular, we describe the necessary properties of subset partition zeta functions and examine a well-known case of a subset partition zeta function, $\zeta_{\Part_{\Z_{\geq 2}}}(s)$, which has previously not been contextualized within partition theory. This will be our motivating example, and we will base our methods on the ways that this function has been studied. In Section 3, we prove our main results, first providing the expression for the logarithm of subset partition zeta functions in terms of subset zeta functions. We then give sufficient conditions in Theorem \ref{zetaContin} for the aforementioned expression to be a valid analytic continuation and prove Theorem \ref{zetaMeroContin}. Finally, we use the complex analysis results from Section 2 to prove Theorem \ref{noZeros}, Corollary \ref{BigCor}, and Theorem \ref{naturalBound}.

\section*{Acknowledgments}

The author thanks Robert Dicks for helpful discussions and unwavering support. The author also thanks Robert Schneider, who first brought this topic to the author's attention and whose guidance was invaluable.

\section{Background}

According to \cite{SZeta}, for any subset $\X\subseteq \Z^+\sminus\{1\}$ and $\Real(s)>1$, we have an Euler product for $\zeta_{\Part_\X}(s)$ of the form
$$\zeta_{\Part_\X}(s) = \prod_{n\in \X} \frac{1}{1-n^{-s}}.$$
This reduces to the Euler product for $\zeta(s)$ when $\X=\Prime$, 
$$\zeta(s) = \zeta_{\Part_\Prime}(s) =\prod_{p\in\Prime} \frac{1}{1-p^{-s}}.$$

When $\X=\Z_{\geq 2}$, we have  
$$\zeta_{\Part_{\Z_{\geq 2}}}(s) = \prod_{n\geq 2}\frac{1}{1-n^{-s}},$$
Taking the logarithm on both sides and expanding $\log(1-n^{-s})$ as a power series yields
\begin{equation}\label{contToyExmp}
    \log\zeta_{\Part_{\Z_{\geq 2}}}(s) = \sum_{m\geq 1}\frac{\zeta(ms)-1}{m}.
\end{equation}
which is valid for $\Real(s)>1$. Since $\zeta(s)$ has analytic continuation to the entire complex plane apart from a pole at $s=1$, we see that $\log\zeta_{\Part_{\Z_{\geq 2}}}(s)$ inherits analytic continuation through Equation \ref{contToyExmp}, with poles at $s=1/m$ for each $m\geq 1$. Estermann \cite{E} showed that the imaginary axis is a natural boundary. 

Equation \ref{contToyExmp} is an analog of the expression for the Riemann zeta function in terms of the prime zeta function $P(s) := \sum_{p\in\Prime} p^{-s}$. We recall the identity
$$\log\zeta(s) = \log\zeta_{\Part_\Prime}(s) = \sum_{m\geq 1}\frac{P(ms)}{m}.$$
Using a generalization of M\"obius inversion found in \cite{LS}, one can also obtain
\begin{equation}\label{PrimeZetaAnalCont}
    P(s) = \sum_{m\geq 1} \mu(m)\frac{\log\zeta(ms)}{m},
\end{equation}
which expresses the prime zeta function in terms of the Riemann zeta function. This is the standard expression to analytically continue $P(s)$ past the line $\Real(s)=1$. Applying this to Equation \ref{contToyExmp} gives the following expression for $\zeta(s)$
\begin{equation}
    \zeta(s) - 1 = \sum_{m\geq 1} \mu(m)\frac{\log\zeta_{\Part_{\Z_{\geq 2}}}(ms)}{m},
\end{equation}
which was found in \cite{MultPartitions}, outside of the context of partition zeta functions.  

In general, we want to understand what happens to $\zeta_{\Part_\X}(s)$ based on the behavior of $\log\zeta_{\PX}(s)$. To this end, we recall the following fact from complex analysis.  

\begin{lemma}\label{expoSings}
    Let $f$ be analytic on a punctured neighborhood of $a\in\C$. If $f$ has either a pole or an essential singularity at $a$, then $e^f$ has an essential singularity at $a$.
\end{lemma}

This result follows by examining the Laurent series or by a standard argument using the Casorati-Weierstrass Theorem. In the case of $\zeta_{\Part_{\Z_{\geq 2}}}(s)$, Lemma \ref{expoSings} implies that $\zeta_{\Part_{\Z_{\geq 2}}}(s)$ has analytic continuation to the right half-plane apart from essential singularities at $s=1/m$ for each $m\geq 1$. This expression as an exponential function also implies that $\zeta_{\Part_{\Z_{\geq 2}}}(s)$ is nonzero everywhere on its domain. We seek to apply this method of analysis to general subset partition zeta functions.

\section{Proofs of Main Results}

Throughout this section we let $\s:= \Real(s)$ for $s\in\C$. Using the Euler product for subset partition zeta functions, we can express their logarithms as a sum of subset zeta functions, as in Equation \ref{contToyExmp}. 

\begin{prop}\label{NewLogZeta}
    Let $\X\subseteq\Z^+\sminus\{1\}$. Then, for $\Real(s)>1$, we have
    \begin{equation}
        \log \zeta_{\PX}(s) = \sum_{m\geq 1}\frac{\zeta_\X(ms)}{m}.
    \end{equation}
\end{prop}

\begin{proof}[Proof of Proposition \ref{NewLogZeta}]
    Consider the Euler product $\zeta_{\Part_\X}(s) = \prod_{n\in \X} \frac{1}{1-n^{-s}}$. Taking the logarithm of both sides gives 
    \begin{align*}
        \log \zeta_{\Part_\X}(s) &= \sum_{n\in \X} -\log(1-n^{-s}) \\
        &= \sum_{n\in \X} \sum_{m\geq 1} \frac{1}{m\cdot n^{ms}} \\
        &= \sum_{n\geq 2} \sum_{m\geq 1} \frac{\Ind_\X(n)}{m\cdot n^{ms}}. 
    \end{align*}
    This series is absolutely convergent for $\Real(s)>1$, which follows immediately from 
    $$\sum_{n\geq 2} \sum_{m\geq 1} \left|\frac{1_\X(n)}{m\cdot n^{ms}}\right| = \sum_{n\geq 2} \sum_{m\geq 1} \frac{\Ind_\X(n)}{m\cdot n^{m\s}} \leq \sum_{n\geq 2} \sum_{m\geq 1} \frac{1}{\left(n^{\s}\right)^m} = \sum_{n\geq 2} \frac{n^{-\s}}{1-n^{-\s}} = \sum_{n\geq 2} \frac{1}{n^\s - 1}<\infty.$$
    \enlargethispage{\baselineskip}
    By absolute convergence, we have
    \begin{align*}
        \log \zeta_{\Part_\X}(s) &= \sum_{m\geq 1} \frac{1}{m}\cdot \sum_{n\geq 2} \frac{\Ind_\X(n)}{n^{ms}} = \sum_{m\geq 1} \frac{\zeta_\X(ms)}{m},
    \end{align*}
    since $1\not\in\X$. 
\end{proof}

\begin{remark}
    We also have an analog of Equation \ref{PrimeZetaAnalCont}, inverting the expression in Proposition \ref{NewLogZeta} to obtain
    \begin{equation}\label{invertedLogFormula}
        \zeta_\X(s) = \sum_{n\geq 2}\frac{\Ind_\X(n)}{n^s} = \sum_{m\geq 1} \mu(m)\frac{\log\zeta_{\PX}(ms)}{m}.
    \end{equation}
    Note that Equation \ref{invertedLogFormula} expresses a traditional Dirichlet series as a sum of logarithms of subset partition zeta functions. As such, a well-understood subset partition zeta function may offer insight into the corresponding subset zeta functions, through this inverted formula.
\end{remark}

Combining Proposition \ref{NewLogZeta} with the expressions for subset zeta functions in Table \ref{examplesTable}, we have the following corollary.

\begin{corollary}\label{logZetaExmps}
    The following expressions for the logarithms of subset partition zeta functions are valid for $\Real(s)>1$:
    \begin{enumerate}[wide, labelwidth=!, labelindent=5pt]
        \item[i.] $\displaystyle \log\zeta_{\Part_{F_k}}(s) = \sum_{m\geq 1}\frac{1}{m}\left(\frac{\zeta(m s)}{\zeta(km s)}-1\right),$ $k\geq2;$
        \item[ii.] $\displaystyle \log\zeta_{\Part_{\Sq}}(s) = \sum_{m\geq 1}\frac{1}{m}\left(\frac{\zeta(2ms)\zeta(3ms)}{\zeta(6ms)}-1\right);$
        \item[iii.] $\displaystyle \log\zeta_{\Part_{\X_{a,q}}}(s) = \sum_{m\geq 1}\frac{1}{m}q^{-ms}\zeta\left(ms,\frac{a}{q}\right),$ $1<a\leq q;$
        \item[iv.] $\displaystyle \log\zeta_{\Part_{\X_{1,q}}}(s) = \sum_{m\geq 1}\frac{1}{m}\left(q^{-ms}\zeta\left(ms,\frac{1}{q}\right)-1\right)$.
    \end{enumerate}
\end{corollary}

Since each of the zeta functions contained within these sums has analytic continuation beyond their original domain, we may expect that the subset partition zeta functions inherit continuation through the expressions in Corollary \ref{logZetaExmps}. We will show that these functions have continuation to the right half-plane $\PRHP:=\{s\in \C:\Real(s)>0\}$. In general, we have the following result.

\begin{theorem}\label{zetaContin}
    Let $\X\subseteq \Z^+\sminus\{1\}$ be such that the subset zeta function $\zeta_\X(s)$ has analytic continuation to $\PRHP\sminus P$, where $P$ is a countable set of points with no accumulation points in $H$. Then, the functions $\log\zeta_{\PX}(s)$ and $\zeta_{\PX}(s)$ have analytic continuation to $\PRHP$ except at the points $E:=\{\rho/m: \rho\in P,m\in\Z^+\}$.
\end{theorem}
\begin{proof}[Proof of Theorem \ref{zetaContin}]
    Let $F(s)$ denote the analytic continuation of $\zeta_\X(s)$ to $\PRHP\sminus P$. By Proposition \ref{NewLogZeta}, we can express $\log\zeta_{\PX}(s)$ as
    \begin{equation}\label{contOfLogZeta}
        \log\zeta_{\PX}(s) = \sum_{m\geq 1}\frac{\zeta_\X(ms)}{m} = \sum_{m\geq 1} \frac{F(ms)}{m}, \quad \Real(s)>1.
    \end{equation}
    The final sum is uniformly convergent on compact subsets of $H\sminus E$, since the tail satisfies $|F(ms)| \leq \zeta(m\s)-1$ for $m> \frac{1}{\s}$. Additionally, $E$ has no accumulation points in $H$ since $P\subset\{s\in\C:\Real(s)\leq 1\}$, which further implies that $H\sminus E$ is open and connected. Thus, Equation \ref{contOfLogZeta} represents a valid analytic continuation of $\log\zeta_{\PX}(s)$ to $H\sminus E$. Finally, we can write
    \begin{equation}\label{analContExpression}
        \zeta_{\PX}(s) = \exp\{\log\zeta_{\PX}(s)\} = \exp\left\{ \sum_{m\geq 1} \frac{F(ms)}{m}\right\}.
    \end{equation}
    Note that $\sum_{m\geq 1}\frac{F(ms)}{m}$ is analytic on the set $\PRHP\sminus E$. Further, the final expression agrees with $\zeta_{\PX}(s)$ for $\Real(s)>1$, so it represents a valid analytic continuation of $\zeta_{\PX}(s)$ to the aforementioned punctured half-plane.
\end{proof}

Theorem \ref{zetaContin} holds for subset zeta functions with very general continuation conditions. We use this theorem to prove the stronger Theorem \ref{zetaMeroContin} in the case of meromorphic continuation.

\begin{proof}[Proof of Theorem \ref{zetaMeroContin}]
    Let $F(s)$ denote the meromorphic continuation of $\zeta_\X(s)$ to $H$. As in the proof of Theorem \ref{zetaContin},
    \begin{equation}\label{meroLogZetaContEq}
        \log\zeta_{\PX}(s) = \sum_{m\geq 1} \frac{F(ms)}{m}
    \end{equation}
    and 
    \begin{equation}\label{meroZetaContEq}
        \zeta_{\PX}(s) = \exp\left\{ \sum_{m\geq 1} \frac{F(ms)}{m}\right\}
    \end{equation}
    represent valid analytic continuations to the domain $\PRHP\sminus\{\frac{\rho_i}{m}:i,m\geq 1\}$. At each $\frac{\rho_i}{m}$, the function $\log\zeta_{\PX}(s)$ either has a pole contributed by the $F(ms)$ term in the sum, or the function is analytic due to cancellation between terms. Thus, Equation \ref{meroLogZetaContEq} is a meromorphic continuation to the entire right half-plane. This further implies that the analytic continuation of $\zeta_{\PX}(s)$ in Equation \ref{meroZetaContEq} has essential singularities at the poles of $\log\zeta_{\PX}(s)$ by Lemma~\ref{expoSings}. 
\end{proof}

\begin{proof}[Proof of Theorem \ref{noZeros}]
    Arguing as in the proof of Theorem \ref{zetaMeroContin}, one can show that $\zeta_{\PX}(s)$ has analytic continuation to $D$ via $\exp\{\log\zeta_{\PX}(s)\}$, except at the poles of $\log\zeta_{\PX}(s)$ where it has essential singularities. We see that $\zeta_{\PX}(s)$ is nonzero whenever $\log\zeta_{\PX}(s)$ is defined. At the poles of $\log\zeta_{\PX}(s)$, $\zeta_{\PX}(s)$ has singularities by Lemma \ref{expoSings}. The result follows.  
\end{proof}

\begin{proof}[Proof of Corollary \ref{BigCor}]
    The analytic continuations to subsets of the right half-plane follow from Theorem \ref{zetaMeroContin}. To find the set of exceptions, we use the expressions from Corollary \ref{logZetaExmps}. For (i), we have
    $$\log\zeta_{\Part_{F_k}}(s) = \sum_{m\geq 1}\frac{1}{m}\left(\frac{\zeta(m s)}{\zeta(km s)}-1\right).$$
    Each summand has poles at $s=\frac{1}{m}$, inherited from $\zeta(ms)$, and at $s=\frac{\rho}{km}$, where $\rho$ is a nontrivial zero of $\zeta(s)$, inherited from the roots of $\zeta(kms)$. Thus, the set of exceptional points for this function (and for $\zeta_{\Part_{F_k}}(s)$) is 
    $$\{1/m:m\in\Z^+\}\cup \{\rho/km:m\in\Z^+,\;\zeta(\rho)=0, \rho \text{ nontrivial}\}.$$
    The other cases are similarly obtained by examining poles of the numerator and roots of the denominator of each summand. 
\end{proof}

\begin{proof}[Proof of Theorem \ref{naturalBound}]
Assuming the truth of the Riemann Hypothesis, all nontrivial roots of $\zeta(s)$ have real part $1/2$, so there cannot be cancellation between terms in the sum expression of $\log\zeta_{\Part_{F_k}}(s)$. The same is true for $\log\zeta_{\Part_\Sq}(s)$, though we require further argument that the poles arising from $\zeta(2ms)$ and $\zeta(3ms)$ do not cancel for inputs of the form $s=\frac{1}{6n}$. A straightforward calculation reveals that the residue of $\log\zeta_{\Part_{\Sq}}(s)$ at $s=\frac{1}{6n}$ is 
$$\frac{1}{n^2}\left(\frac{\zeta(3/2)}{18\zeta(3)}+\frac{\zeta(2/3)}{12\zeta(2)}\right).$$
A computation in Sage shows that 
$$\frac{\zeta(3/2)}{18\zeta(3)}+\frac{\zeta(2/3)}{12\zeta(2)}\approx -0.00326.$$ 
Thus, the residue is nonzero and the pole is not canceled. It then follows that $\log\zeta_{\Part_{F_k}}(s)$ and $\log\zeta_{\Part_\Sq}(s)$ share every pole with each of their summands.  

We now show that the imaginary axis is a natural boundary for $\log\zeta_{\Part_{F_k}}(s)$. We begin by enumerating the nontrivial roots of $\zeta(s)$ with positive imaginary part as 
$$\{\rho_1,\rho_2,\dots\}=\left\{\frac{1}{2}+\gamma_1i,\frac{1}{2}+\gam_2i,\dots\right\},$$ 
with $0< \gam_1\leq\gam_2\leq\cdots$. For any $x>0$ and each $\gam_j$, denote by $N_j$ the closest integer to $\frac{\gam_j}{kx}$. This implies that $|\frac{\gam_j}{kx}-N_j|\leq \frac{1}{2}$ for each $j\geq 1$. This also implies that each pair $\gam_j,N_j$ satisfies 
$$\left|x-\frac{\gam_j}{kN_j}\right| = \frac{x}{N_j}\left|N_j-\frac{\gam_j}{kx}\right| \leq \frac{x}{2N_j}.$$ 
Now let $\e>0$ and note that $N_j\to\infty$ as $j\to\infty$, since the sequence of $\gam_j$ grows arbitrarily large. As such, we can choose $K_1\in\Z^+$ such that $\frac{x}{2N_j}<\frac{\e}{2}$ for each $j\geq K_1$. Additionally, choose $K_2\in \Z^+$ such that $\frac{1}{2kN_j}<\frac{\e}{2}$ for $j\geq K_2$. If $j\geq \max\{K_1,K_2\}$, then 
$$\left|ix - \frac{\rho_j}{kN_j}\right| \leq \frac{1/2}{kN_j}+ \left|x-\frac{\gam_j}{kN_j}\right| \leq \frac{1}{2kN_j} + \frac{x}{2N_j} < \e.$$ 
Since this holds for any $\e>0$, any neighborhood of $ix$ on the imaginary axis contains a pole of $\log\zeta_{\Part_{F_k}}(s)$, for $x>0$. Since $\zeta(\overline{s})=\overline{\zeta(s)}$, the same conclusion for $x<0$ holds. The case of $x=0$ is even simpler, as $|\rho_1/km|\to 0$ as $m\to\infty$. This implies that the imaginary axis is a natural boundary for $\log\zeta_{\Part_{F_k}}(s)$. Since $\log\zeta_{\Part_{\Sq}}(s)$ has poles of the form $\rho/6m$ for any nontrivial zeta zero $\rho$ and $m\geq 1$, applying the previous arguments with $k=6$ proves the same for $\log\zeta_{\Part_\Sq}(s)$. By Theorem \ref{zetaMeroContin}, $\zeta_{\Part_{F_k}}(s)$ and $\zeta_{\Part_{\Sq}}(s)$ have essential singularities at the poles of $\log\zeta_{\Part_{F_k}}(s)$ and $\log\zeta_{\Part_{\Sq}}(s)$ respectively, so each of these partition zeta functions must also have the imaginary axis as a natural boundary. 
\end{proof}

\begin{remark}
We expect that the imaginary axis is also a natural boundary for $\log\zeta_{\Part_{\X_{a,q}}}(s)$ and $\zeta_{\Part_{\X_{a,q}}}(s)$, though proving this fact would likely require more technical methods, similar to those of Estermann \cite{E}, due to the lower density of poles. 
\end{remark}

\end{document}